\documentclass[10pt]{amsart} 
\usepackage{latexsym,amssymb, amsthm,amsfonts,amsmath,amssymb,amstext,amsthm}
\usepackage[mathscr]{euscript}
\usepackage[abbrev]{amsrefs}
\usepackage{cite}
\usepackage[all]{xy}
\usepackage[T1]{fontenc}
\usepackage{lmodern}

\newcommand{\cb}{\overline{C}} 
\newcommand{\ccc}{\mathscr{C}}

\newcommand{\fff}{\mathscr{F}} 

\newcommand{\gon}{{\rm gon}} 

\newcommand{\obp}{\overline{\mathcal{O}}_P}

\newcommand{\oo}{\mathcal{O}} 
\newcommand{\op}{\mathcal{O}_P} 
\newcommand{\pb}{\overline{P}} 
\newcommand{\sss}{{\rm S}}

\newcommand{\ww}{\omega} 

\newtheorem{thm}{Theorem}[section]
\newtheorem{prop}[thm]{Proposition}
\newtheorem{lem}[thm]{Lemma}
\newtheorem{ex}[thm]{Example}
\newtheorem{defi}[thm]{Definition}
\newtheorem{rem}[thm]{Remark}
\newtheorem{cor}[thm]{Corollary}

\begin{document}

\title{On the gonality of unicuspidal monomial curves}

\thanks{}



\author[L. Feital]{Lia Feital}
\address{Departamento de Matem\'atica, CCE, UFV
Av. P H Rolfs s/n, 36570-000 Vi\c{c}osa MG, Brazil}
\email{liafeital@ufv.br}

\author[N. Galdino]{Naam\~a Galdino}
\address{Departamento de Matemática, Universidade Regional do Cariri, Campus Bárbara de Alencar, Av. Francisco Ademar de Andrade 915, 63150-000 Campos Sales CE, Brazil}
\email{naama.silva@urca.br}


\author[A. Souza]{\'Atila Souza}
\address{Instituto Federal de Educação, Ciência e Tecnologia de Minas Gerais, IFMG Campus Arcos Av. Juscelino Kubitschek 485, Bairro Brasília, 35588-000 Arcos MG, Brazil.}
\email{atila.souza@ifmg.edu.br}





\begin{abstract}
We study the gonality of unicuspidal monomial curves, that is, rational curves with a single
unibranch singular point whose local ring is determined by a numerical semigroup $S$. We
classify the tetragonal unicuspidal monomial curves in terms of their semigroups. We also show
that $\mbox{gon}(C)\le n+1$, where $n$ is the number of blocks of consecutive gaps of $S$, and
characterize the curves attaining this bound. Moreover, we give a criterion for the gonality to
be equal to the multiplicity. Finally, we exhibit a family of semigroups whose gonality is smaller than both $n+1$ and the
multiplicity.
\end{abstract}

\maketitle

\section{Introduction}\label{Intro}

The gonality of a smooth projective curve is the smallest degree of a nonconstant morphism from
the curve to $\mathbb P^1$. For an integral and projective curve $C$, possibly singular, the
gonality of $C$, denoted by $\gon(C)$, is defined as the smallest degree of a torsion-free sheaf
of rank one on $C$ with at least two independent global sections. With this definition,
singular points may contribute to the gonality. If such a curve has arithmetic genus $g\ge2$, then $\gon(C)\le g$ \cite[Thm.~3.0.1]{VL}, which refines the
bound $\gon(C)\le g+1$ of \cite[Thm.~2.2]{CFM}.
 
Gonality of unicuspidal rational curves which are not necessarily monomial was studied in \cite{GMN}, where the gonality and the canonical models of two families of such curves were computed. Another line of work concerns curves with a hyperelliptic cusp, that is, a cusp whose semigroup contains $2$. Unlike the smooth case, where $2$ belongs to the Weierstrass semigroup of a point if and only if the curve is hyperelliptic, such curves need not be hyperelliptic. Those which are not hyperelliptic were described in genus $3$ in \cite{CFM}, genus $4$ in \cite{VL} and genus $5$ in \cite{NG}; in genus $4$ and $5$, they are all trigonal, with gonality computed by a base point free linear system. In all these works the gonality depends on the coefficients of a parametrization of the curve, and not only on its semigroup (see Remark~\ref{rem:nonmon}). In contrast, by restricting to monomial curves, the gonality becomes a purely combinatorial invariant of $\sss$, which allows us to obtain classifications and bounds valid for every genus.

In this paper we consider unicuspidal monomial curves, that is, rational curves $C$ with a unique
singular point $P$, which is unibranch, and whose local ring at $P$ is monomial. Such a curve is
determined by the semigroup of values $\sss\subset\mathbb N$, and we write
$$\sss=\{0\}\cup[\alpha_1,\alpha_1+k_1]\cup\cdots\cup[\alpha_{n-1},\alpha_{n-1}+k_{n-1}]\cup[\beta,\infty),$$
with consecutive components separated by gaps. Here $\alpha_1$ is the multiplicity of $P$,
$\beta$ is the conductor and $n$ is the number of blocks of consecutive gaps of $\sss$. These curves are a natural source of examples of singular curves, since many of their
invariants, such as the Clifford index, can be read off from $\sss$; see, for instance,
\cite[Thm.~5.4]{FGMS}.
 
By \cite[Lem.~5.1.(ii)]{FGMS}, the gonality of a unicuspidal monomial curve is computed by a
sheaf of the form $\mathcal O_C\langle1,t^r\rangle$, whose degree is $r+\#D_r$, where
$D_r=(\sss+r)\setminus\sss$. Hence $\gon(C)=\min(r+\#D_r)$ with $r>0$.

Using this description, the trigonal unicuspidal monomial curves were classified in
\cite[Thm.~5.3]{FGMS}. The starting point of this paper was to extend this classification to
the next case. In Section~\ref{sctetra}, we classify the tetragonal unicuspidal monomial curves in
terms of their semigroups (Theorem~\ref{tetra}). The classification has four cases, according
to whether the gonality is computed by $\mathcal O_C\langle1,t^r\rangle$ with $r=1,2,3$ or $4$:
semigroups with exactly three blocks of gaps, semigroups with exactly one nonzero element $s$
such that $s+2\notin\sss$, semigroups with $(\sss\setminus\{0\})+3\subset\sss$, and semigroups
of multiplicity $4$.
 
The trigonal and tetragonal cases suggest some general patterns: in both, the gonality is
computed either by $\mathcal O_C\langle1,t\rangle$, whose degree is $n+1$, by the multiplicity
$\alpha_1$, or by a sheaf $\mathcal O_C\langle1,t^r\rangle$ with $D_r=\{r\}$. Motivated by this,
in Section~\ref{general} we study each of these situations for arbitrary gonality. Our main
result there is the following.

\begin{thm}
Let $C$ be a unicuspidal monomial curve with associated semigroup
$\sss=\{0\}\cup[\alpha_1,\alpha_1+k_1]\cup\cdots\cup[\alpha_{n-1},\alpha_{n-1}+k_{n-1}]\cup[\beta,\infty)$,
$n\ge2$, with consecutive components separated by gaps, so that $\sss$ has $n$ blocks of gaps. Then
\begin{itemize}
\item[(i)] $\gon(C)\le n+1$;
\item[(ii)] $\gon(C)=n+1$ if and only if $\alpha_1\ge n+1$ and, for every $r=2,\dots,n$,
$\#D_r\ge n+1-r$;
\item[(iii)] if $k_i=0$ for all $i$, then $\gon(C)=n+1$ if and only if $\alpha_1\ge n+1$ and, for every
$r=2,\dots,n-1$, $\#J_r\le r-1$, where $J_r$$:=\{j\in\{1,\dots,n-1\}:\alpha_j+r\in\sss\}$.
\end{itemize}
\end{thm}

This is Theorem~\ref{thmg}. The bound in (i) refines, for monomial curves, the bound
$\gon(C)\le\dim(\mathcal O_P/\mathcal C_P)+1$ of \cite[Thm.~1.(iii)]{A}, since
$\dim(\mathcal O_P/\mathcal C_P)$ is the number of elements of $\sss$ smaller than $\beta$, which
is at least $n$.

We complement Theorem~\ref{thmg} with several results. In Lemma~\ref{lem:gaps}, we give a lower
bound for the gonality depending only on the lengths of the blocks of gaps, which implies that
$\gon(C)=n+1$ whenever every block of gaps has length at least $n$
(Corollary~\ref{cor:biggaps}). Combined with $\gon(C)\le\alpha_1$, Theorem~\ref{thmg}(i) also recovers the bound
$\gon(C)\le\lfloor(g+3)/2\rfloor$ of \cite[Thm.~3(ii)]{CFMt} in the monomial case, including
Gorenstein curves (Remark~\ref{rem:BN}).

We then study curves whose gonality is smaller than ${n+1}$. In Proposition~\ref{prop1}, we give
a criterion for the gonality to be equal to the multiplicity, and Corollary~\ref{cor1} shows
that the semigroups ${\{0,\alpha,2\alpha,\dots,(n-1)\alpha\}\cup[n\alpha,\infty)}$ have gonality
${\min\{\alpha,n+1\}}$. Finally, in Proposition~\ref{prop2}, we exhibit a family of semigroups,
built from blocks translated by a fixed step $r$, whose gonality ${r+1}$ is strictly smaller than
both the multiplicity and ${n+1}$.

The paper is organized as follows. In Section~\ref{prelim}, we recall the basic facts on linear systems, gonality, semigroups of
values and monomial curves. In Section~\ref{sctetra}, we
prove the classification of tetragonal curves, and in Section~\ref{general}, the bounds for
the gonality. Both sections end with examples.

\section{Preliminaries}
\label{prelim}

Let $C$ be an integral and projective curve of arithmetic genus $g$ defined over an
algebraically closed field $k$. We denote by $\oo_C$, or simply $\oo$, the structure sheaf of
$C$, and by $\ww$ its dualizing sheaf. Recall that a point $P\in C$ is \emph{Gorenstein} if the
stalk $\ww_P$ is a free $\oo_P$-module. The curve $C$ is said to be \emph{Gorenstein} if all of
its points are Gorenstein, or equivalently, if $\ww$ is invertible. 

\subsection{Linear Series}
Following \cite{AK}, a \emph{linear system of degree $d$ and dimension $r$} on $C$ (referred to
as a $g_d^r$ for short) is a set of exact sequences, identified by a pair
$$
(\fff,V)= \{0\to \mathscr{I} \stackrel{\iota_{x}}{\longrightarrow} \ww \longrightarrow \mathscr{Q}_\lambda \to 0\}_{x\in V\setminus\{0\}}
$$
where $\fff$ is a torsion-free sheaf of rank $1$ on $C$ with
$\deg \fff :=\chi (\fff )-\chi (\mathcal{O}) = d$, and $V$ is a nonzero subspace of $H^{0}(\fff)$
of dimension $r+1$. Also, $\mathscr{I} := \mathcal{H}{\rm om}(\fff,\ww)$ and, as
$x\in V\setminus\{0\}$, it induces an injection $\varphi_x:\oo\hookrightarrow\fff$; so set
$\iota_{x}:=\mathcal{H}{\rm om}(\varphi_x,\ww)$. Finally, let $\lambda\in\mathbb{P}(V^*)$ be the
point associated to $x$; then $\mathscr{Q}_{\lambda}=\text{coker}(\iota_x)$.

Note that, if $\oo\subset\fff$, then
\begin{equation*}\label{eqdega}
 \deg\fff = \sum_{P\in C} \dim\bigl(\fff_P\big/\op \bigr).
\end{equation*}

In addition, call a point $P\in C$ a \emph{base point of $(\fff,V)$} if, for all $x\in V$, the
injection $\varphi_{x,P} :\op\hookrightarrow\fff_P$ is not an isomorphism. Call a base point
\emph{removable} if it is not a base point of $(\oo\langle V\rangle,V)$, where
$\oo\langle V\rangle$ is the $\oo$-submodule of $\fff$ generated by $V$. Say $(\fff,V)$ is
\emph{base point free} if it has no base points. If $\fff$ is invertible and it is generated by
$V$, then the linear system induces a morphism $C\to\mathbb{P}^r$. If $(\fff,V)$ is complete,
i.e., $V=H^0(\fff)$, then write $(\fff,V)=|\fff|$.

\begin{defi}
The \emph{gonality} of $C$ is the minimal $d$ for which there is a $g_d^1$ on $C$, or
equivalently, for which there is a torsion-free sheaf $\fff$ of rank $1$ on $C$ of degree $d$ and
$h^0(\fff)\geq 2$. Denote the gonality of $C$ by $\gon(C)$. Let $\fff$ be a torsion-free sheaf
of rank 1 on $C$. Say $\fff$ \emph{contributes} to the gonality if $h^0(\fff)\geq 2$, and say
$\fff$ \emph{computes} the gonality if, besides, $\deg(\fff)=\gon(C)$.
\end{defi}

\subsection{Semigroup of Values}\label{sbssem}
Let $P$ be a \emph{unibranch} point of $C$, that is, there is a unique point $\pb$ in the
normalization $\cb$ which lies over $P$. As $\pb$ is smooth, its local ring
$\oo_{\cb,\pb}$ is a discrete valuation domain. Let $k(C)$ be the field of rational functions
of $C$ (which agrees with the field of fractions of $\oo_{\cb,\pb}$). We have a
\emph{valuation map}
$$
v_{\pb}: k(C)^*\longrightarrow\mathbb{Z}.
$$

So, for any $x\in k(C)^*$, set
\begin{equation*}
\label{equval}
v(x)=v_{P}(x):=v_{\pb}(x)\in\mathbb{Z}.
\end{equation*}

The \emph{semigroup of values} of $P$ is
$$
\sss=\sss_P:=v(\op ).
$$

The set of \emph{gaps} of $\sss$ is
$$
{\rm G} :=\mathbb{N}\setminus\sss,
$$
where $\mathbb N=\{0,1,2,\dots\}$. We write ${\rm G}={\rm G}_{1}\cup\cdots\cup{\rm G}_{n}$, where
the ${\rm G}_{i}$ are the maximal intervals contained in ${\rm G}$, called \emph{blocks of gaps} of $\sss$. 

The last gap $\gamma:=\max{\rm G}$ is called the \emph{Frobenius number} of $\sss$. Set
\begin{equation*}
\label{equaab}
\alpha :={\rm min}(\sss\setminus\{ 0\})\ \ \ \ \text{and}\ \ \ \beta :=\gamma+1.
\end{equation*}

Both numbers contain relevant local and geometric information. The value $\alpha$ corresponds
to the \emph{multiplicity} of $P\in C$, while $\beta$, called the \emph{conductor} of $\sss$,
satisfies
$$
v(\ccc_P)=\{ s\in\sss \,|\, s\geq\beta\}.
$$

Similarly, the invariant
$$
\delta =\delta_P :=\#({\rm G})
$$
agrees with the \emph{singularity degree} of $P\in C$, that is,
\begin{equation*}
\label{equdlt}
\delta=\dim(\obp/\op).
\end{equation*}

As is well known, if $\overline{g}$ is the \emph{geometric genus} of $C$, i.e., the arithmetic
genus of $\cb$, then
\begin{equation}
\label{equggb}
g=\overline{g}+\sum_{P\in C}\delta_P.
\end{equation}

Assume $C$ is rational and \emph{unicuspidal}, that is, $C$ has only one singular point $P$,
and $P$ is unibranch. Then \eqref{equggb} yields $g=\delta_P$, which is why $\delta$ is often
called the \emph{genus} of the semigroup $\sss$.

\subsection{Monomial Curves}
A curve $C$ is said to be \textit{monomial}, if it is the image of a map
\begin{gather*}
\begin{matrix}
\mathbb{P}^1 & \longrightarrow & \mathbb{P}^m  \\
(s:t)  & \longmapsto     & (s^{n_m}:s^{n_m-n_1}t^{n_{1}}: \cdots : s^{n_m-n_{m-1}}t^{n_{m-1}}:t^{n_{m}})
\end{matrix}
\end{gather*} 
which, for short, we write
$$
C = (1:t^{n_{1}}: \cdots : t^{n_{m-1}}:t^{n_{m}}).
$$

If $n_1\geq 2$, then $P=(1:0:\ldots:0)$ is a singular point of $C$. For the remainder, we assume $C$ is \emph{unicuspidal}, that is, it has only one singularity (which is a cusp). Also, we assume $P$ is this point. Then $Q:=(0:\ldots:0:1)$, which is the point of $C$ at infinity, is regular, which happens iff $n_{m}=n_{m-1}+1$. Now recall \eqref{sbssem}.   Let $\sss$ be the semigroup of $P$, let ${\rm G}$ be the set of gaps of $\sss$, and $\gamma$ be its Frobenius number. As $C$ is assumed to be unicuspidal, then we will refer to $\sss$ as the \emph{semigroup} of $C$.

The gonality of a unicuspidal monomial curve can be computed in terms of its semigroup, as follows.

\begin{lem}\label{lem:gonmin}
Let $C$ be a unicuspidal monomial curve with semigroup $\sss$, and for $r>0$ let
$D_r:=(\sss+r)\setminus\sss$. Then the sheaf $\fff=\mathcal O_C\langle1,t^r\rangle$ satisfies
\begin{equation}\label{degfff}
\deg(\fff)=r+\#D_r,
\end{equation}
and
\begin{equation}\label{gonmin}
\gon(C)=\min\,\big(r+\#D_r\big).
\end{equation}
Moreover, $D_r=\emptyset$ if $r\in\sss$, and $r\in D_r$ otherwise; in particular,
$\gon(C)\le\alpha$.
\end{lem}

\begin{proof}
For every $R\in C$ we have $\fff_{R}=\mathcal{O}_{R}+t^{r}\mathcal{O}_{R}$. If
$R\in C\setminus\{P,Q\}$, then $\fff_R=\oo_R$, and thus $\deg_R(\fff)=0$. On the other hand,
$\fff_{Q}=t^{r}\mathcal{O}_{Q}$, so $\deg_Q(\fff)=r$, and
$\deg_{P}(\fff)=\#\big(v(\fff_{P})\setminus\sss\big)$. Since $C$ is monomial,
$v(\fff_{P})=\sss+r$, so $\deg_P(\fff)=\#D_r$, which proves \eqref{degfff}. By
\cite[Lem.~5.1.(ii)]{FGMS}, the gonality of $C$ is computed by a sheaf of the form
$\mathcal{O}_{C}\langle1,t^{r}\rangle$ with $r>0$, which gives \eqref{gonmin}. If $r\in\sss$,
then $\sss+r\subset\sss$, so $D_r=\emptyset$; otherwise $r=0+r\in(\sss+r)\setminus\sss$.
Taking $r=\alpha$ gives $\gon(C)\le\alpha$.
\end{proof}

\begin{rem}\label{rem:sketch}
For the reader's convenience, we sketch the proof of \cite[Lem.~5.1.(ii)]{FGMS}. Assume $\fff$ computes the gonality of $C$. Any torsion free sheaf of rank $1$ with a global section can be embedded in the constant sheaf of rational functions $\mathcal{K}$ so that $\oo\subset\fff\subset\mathcal{K}$. As $h^0(\fff)\geq2$, there is $z\in H^0(\fff)\setminus k$, and $\oo_C\langle1,z\rangle\subset\fff$, so $\deg\oo_C\langle1,z\rangle\le\deg\fff$; hence we may assume $\fff=\oo_C\langle1,z\rangle$. Write $z=t^{a}f/h$, with $f,h\in k[t]$ with no common factor, and not having zero as a root either. As $\deg(x\fff)=\deg(\fff)$ for any $x\in k(C)$, replacing $\fff$ by $t^{-a}\fff$ if necessary, we may assume $a\geq0$; and replacing $z$ by $z-z(0)$ if necessary, we may assume $a>0$.

Set $\mathcal{G}:=\oo_C\langle1,t^{a}\rangle$. We show that $\deg(\mathcal{G})\leq\deg(\fff)$. Let $Q$ be the point at infinity, and set $U:=C\setminus\{P\}$. Then
$$
\deg_U(\fff)=\deg_{U\setminus\{Q\}}(\fff)+\deg_Q(\fff)=\deg(h)+\max\{0,\,a+\deg(f)-\deg(h)\}.
$$
If the maximum is $0$, then $\deg(h)\geq a+\deg(f)\geq a$; otherwise, $\deg_U(\fff)=a+\deg(f)\geq a$. In both cases, $\deg_U(\fff)\geq a=\deg_U(\mathcal{G})$. On the other hand, since $v(zy)=a+v(y)$ for every $y\in\op$, we have $\sss+a\subset v(\fff_P)$, and so
$$
\deg_P(\fff)=\#(v(\fff_P)\setminus\sss)\geq\#\big((\sss+a)\setminus\sss\big)=\#(v(\mathcal{G}_P)\setminus\sss)=\deg_P(\mathcal{G}),
$$
where monomiality is used in the second equality. Therefore $\deg(\mathcal{G})\le\deg(\fff)=\gon(C)$, and, as $h^0(\mathcal{G})\geq2$, the sheaf $\mathcal{G}$ computes the gonality.
\end{rem}

\begin{rem}\label{rem:nonmon}
For unicuspidal curves which are not monomial, the gonality is not determined by the
semigroup. For instance, by \cite[Ex.~5.1]{CFMt}, the
rational curve of genus $5$ given by the projective closure of
$\operatorname{Spec} k[x^4,\,x^5+x^7,\,x^{10},\,x^{11}]$ has gonality $4$. Its semigroup is
$\sss=\{0,4,5\}\cup[8,\infty)$, whereas the monomial curve with the same semigroup has gonality
$\min(r+\#D_r)=1+\#\{1,6\}=3$.
\end{rem}

\section{Characterization of tetragonal monomial curves}\label{sctetra}

In this section, we classify the tetragonal unicuspidal monomial curves. Since the gonality is
computed by a sheaf $\mathcal O_C\langle1,t^r\rangle$, a tetragonal curve has such a sheaf of
degree $4$, and we will see that necessarily $r\in\{1,2,3,4\}$. Each of these values of $r$
gives one of the cases of the following theorem.

\begin{thm}\label{tetra}
Let $C$ be a unicuspidal monomial curve with semigroup $\sss$, multiplicity $\alpha$, and let
$n$ be the number of blocks of consecutive gaps of $\sss$. Then $C$ is tetragonal if and only if
at least one of the following holds:
\begin{itemize}
\item[(i)] $\sss=\{0\}\cup[\alpha,\alpha+k_1]\cup[\alpha_2,\alpha_2+k_2]\cup[\beta,\infty)$
with $\alpha\ge4$, $k_i\ge0$, $\alpha_2\ge\alpha+k_1+2$ and $\beta\ge\alpha_2+k_2+2$, where, if
$k_1=k_2=0$, then $\alpha_2-\alpha>2$ or $\beta-\alpha_2>2$; or
\item[(ii)] $\sss=\{0\}\cup\{a,a+2,\dots,a+2k\}\cup(b+2\mathbb N)\cup(c+2\mathbb N)$ and $n\ge3$,
where $k\ge0$, $b=a+2(k+q)$ with $q\ge2$, $c$ has parity different from that of $a$, and
$\min\{a,c\}\ge5$; or
\item[(iii)] $\sss$ is of one of the forms
\begin{itemize}
\item[(a)] $\{0,\alpha,\alpha+3,\dots,\alpha+3k\}\cup[\beta,\infty)$, with $\alpha\ge5$, $k\ge1$ and
$2\le\beta-(\alpha+3k)\le3$;
\item[(b)] $\{0\}\cup\bigcup_{j=0}^{k}\{\alpha+3j,\alpha+3j+1\}\cup[\beta,\infty)$, with $\alpha\ge6$,
$k\ge1$ and $\beta=\alpha+3k+3$;
\item[(c)] $\{0,\alpha,\alpha+3,\dots,\alpha+3k\}\cup\bigcup_{j=0}^{k_1}\{\eta+3j,\eta+3j+1\}\cup[\beta,\infty)$,
with $\alpha\ge4$, $k,k_1\ge0$, $2\le\eta-(\alpha+3k)\le3$ and $\beta=\eta+3k_1+3$; or
\end{itemize}
\item[(iv)] $\alpha=4$, $n\ge3$ and $\sss\neq\{0,4,6,\dots,2k-2\}\cup[2k,\infty)$ for every $k\ge4$.
\end{itemize}
\end{thm}

\begin{proof}
By Lemma~\ref{lem:gonmin}, we have $\gon(C)\le\alpha$, so we may assume $\alpha\ge4$. Then $1,2,3\notin\sss$, and:
\begin{itemize}
\item for $r=1$, $D_1$ consists of $1$ and of the successor of the last element of each finite
component of $\sss\setminus\{0\}$, so $\deg\mathcal O_C\langle1,t\rangle=n+1$;
\item for $r=2$, $\deg\mathcal O_C\langle1,t^2\rangle=2+\#D_2\ge3$, with equality if and only if
$\#D_2=1$;
\item for $r=3$, $\deg\mathcal O_C\langle1,t^3\rangle=3+\#D_3\ge4$, with equality if and only if
$D_3=\{3\}$;
\item for $r=4$, $\deg\mathcal O_C\langle1,t^4\rangle\ge4$, with equality if and only if
$4\in\sss$, that is, $\alpha=4$;
\item for $r\ge5$, $\deg\mathcal O_C\langle1,t^r\rangle\ge r\ge5$.
\end{itemize}

Therefore $C$ is tetragonal if and only if $\alpha\ge4$, $n\ge3$, $\#D_2\ge2$ and the gonality
is computed by $\mathcal O_C\langle1,t^r\rangle$ with $r\in\{1,2,3,4\}$, that is, at least one of
the following holds: $n=3$, $\#D_2=2$, $D_3=\{3\}$ or $\alpha=4$. These four conditions
correspond, respectively, to items (i)--(iv) of the statement.

\textbf{To prove (i)}, assume that the gonality is computed with $r=1$, that is, $n=3$. This means that the semigroup $\sss$ has exactly two finite components besides $\{0\}$, that is,
$\sss=\{0\}\cup[\alpha,\alpha+k_1]\cup[\alpha_2,\alpha_2+k_2]\cup[\beta,\infty)$ with
$\alpha_2\ge\alpha+k_1+2$ and $\beta\ge\alpha_2+k_2+2$. We claim that $\#D_2=1$ if and only if
$k_1=k_2=0$, $\alpha_2-\alpha=2$ and $\beta-\alpha_2=2$. Indeed, if $k_1\ge1$, then
$\alpha+k_1+1=(\alpha+k_1-1)+2$ is a gap lying in $D_2$, and similarly, if $k_2\ge1$, then
$\alpha_2+k_2+1\in D_2$. If $k_1=k_2=0$, then $D_2\setminus\{2\}$ consists of those of
$\alpha+2$ and $\alpha_2+2$ which are not in $\sss$, and $\alpha+2\in\sss$ if and only if
$\alpha_2=\alpha+2$, while $\alpha_2+2\in\sss$ if and only if $\beta=\alpha_2+2$. Hence the
condition $\#D_2\ge2$ is exactly the condition in item (i), and $\sss$ agrees with (i).
Conversely, every $\sss$ as in (i) satisfies $\alpha\ge4$, $n=3$ and $\#D_2\ge2$, so $C$ is
tetragonal.

\textbf{To prove (ii)}, assume that the gonality is computed with~$r=2$, that is,~\mbox{$\#D_2=2$}. This means
that there is exactly one $s\in\sss\setminus\{0\}$ with $s+2\notin\sss$. Consider the elements of
$\sss\setminus\{0\}$ of a fixed parity. If $s$ does not have this parity, they form a set closed
under adding $2$, so they are $\{c,c+2,c+4,\dots\}$, where $c$ is the smallest of them. If $s$
has this parity, then they are $\{a,a+2,\dots,a+2k=s\}\cup\{b,b+2,b+4,\dots\}$, where $a$ is the
smallest of them and $b$ is the smallest one greater than $s$; since $s+2\notin\sss$, we have
$b\ge s+4$, that is, $b=a+2(k+q)$ with $q\ge2$. Here $\alpha=\min\{a,c\}$, and we may
assume $\alpha\ge5$, since the case $\alpha=4$ is treated in (iv). Together with $n\ge3$, this
shows that $\sss$ agrees with (ii). Conversely, every $\sss$ as in (ii) satisfies $\alpha\ge5$,
$n\ge3$ and $D_2=\{2,a+2k+2\}$, so $C$ is tetragonal.

\textbf{To prove (iii)}, assume that the gonality is computed with $r=3$, that is, $D_3=\{3\}$. This means
that $(\sss\setminus\{0\})+3\subset\sss$. Let $x<y<z$ be the smallest elements of~$\sss\setminus\{0\}$ in each of the three residue classes modulo~$3$. Then
\mbox{$\sss\setminus\{0\}=(x+3\mathbb N)$}${}\cup(y+3\mathbb N)\cup(z+3\mathbb N)$ and~$\beta=z-2$, since $z-1$ and $z-2$ lie in the classes of $x$ and $y$ and are at least the smallest element of their class, so they lie in $\sss$, while $z-3\notin\sss$. Below $y$,
the elements of $\sss$ are $x,x+3,\dots$, which are isolated; from $y$ on, each element of the
class of $x$ is adjacent to one element of the class of $y$, so the elements of $\sss$ below
$\beta$ come in pairs of consecutive integers spaced by $3$. If there are no pairs, $\sss$ is as
in (a); if there are no isolated elements, $\sss$ is as in (b); otherwise, $\sss$ is as in (c).
The conditions on the differences express that $x$, $y$ and $z$ lie in distinct residue
classes, and in (a) and (b) we may assume $\alpha\ge5$, since the case $\alpha=4$ is treated in
(iv); in (b), $\alpha\ge6$ is forced by $\sss$ being a semigroup. Thus $\sss$ agrees with (iii).
Conversely, let $\sss$ be as in (a), (b) or (c). Adding $3$ maps each isolated element
$\alpha+3i$ to the next one, each pair to the next pair, the last isolated element $\alpha+3k$
to $\alpha+3k+3$, which is $\ge\beta$ in (a) and equals $\eta$ or $\eta+1$ in (c), and the
last pair to $\{\beta,\beta+1\}$ in (b) and (c). Hence $(\sss\setminus\{0\})+3\subset\sss$, that
is, $D_3=\{3\}$. Moreover, counting the blocks of gaps gives $n=k+2\ge3$ in (a) and (b), and
$n=k+k_1+3\ge3$ in (c). Finally, $\alpha+2\in D_2$ in (a) and (b), and $\eta+2\in D_2$ in (c),
so $\#D_2\ge2$. Therefore $C$ is tetragonal.

\textbf{To prove (iv)}, assume that the gonality is computed with $r=4$, that is, $\alpha=4$. Then $C$ is
tetragonal if and only if $n\ge3$ and $\#D_2\ge2$. Since $2\in D_2$, we have $\#D_2=1$ if and
only if $(\sss\setminus\{0\})+2\subset\sss$. As $4\in\sss$, this means that every even number
$\ge4$ lies in $\sss$, and that the odd elements of $\sss$ are all the odd numbers from some
point on. Since $n\ge3$, this happens if and only if $\sss=\{0,4,6,\dots,2k-2\}\cup[2k,\infty)$
for some $k\ge4$. Hence $\sss$ agrees with (iv), and conversely every $\sss$ as in (iv) gives a
tetragonal curve.
\end{proof}

We close this section with explicit examples showing that each case of Theorem~\ref{tetra}
actually occurs; in particular, both configurations of item (ii), consecutive and interleaved
progressions, appear.
 
\begin{ex}\label{ex:tetra}
Consider the semigroups in the table below, where $C$ denotes the unicuspidal monomial curve
with semigroup $\sss$ and the last column gives the value of $r$ for which the sheaf
$\mathcal O_C\langle1,t^r\rangle$ computes the gonality. In (i), $\sss$ has two finite
components besides $\{0\}$, so $n=3$ and $\mathcal O_C\langle1,t\rangle$ has degree $4$. The two
examples of (ii) show the two possible configurations of item (ii): in the first one, the
progressions $\{5,7\}$ and $\{8,10,12,\dots\}$ are consecutive ($a=5$, $k=1$, $b=13$, $c=8$),
while in the second one the progression $\{9\}$ lies between the even elements
$6,8,10,12,\dots$ ($a=9$, $k=0$, $b=15$, $c=6$); in both cases $\#D_2=2$. In the examples of
(iii), $D_3=\{3\}$: in (a), $\alpha=6$, $k=4$ and $\beta-(\alpha+3k)=2$; in (b), $\alpha=9$ and
$k=2$; and in (c), $\alpha=8$, $k=1$, $\eta=13$ and $k_1=0$. Finally, in (iv), $\alpha=4$ and
$n=4$. In every example, the gonality is computed only by the sheaf
$\mathcal O_C\langle1,t^r\rangle$ with the value of $r$ given in the table.

\bigskip

\begin{center}
\renewcommand{\arraystretch}{1.25}
\begin{tabular}{llcc}
\hline
Case & $\sss$ & $n$ & $r$ \\
\hline
(i) & $\{0,7,8\}\cup[13,17]\cup[19,\infty)$ & $3$ & $1$ \\
(ii) & $\{0,5,7,8,10\}\cup[12,\infty)$ & $4$ & $2$ \\
(ii) & $\{0,6,8,9,10,12\}\cup[14,\infty)$ & $4$ & $2$ \\
(iii)(a) & $\{0,6,9,12,15,18\}\cup[20,\infty)$ & $6$ & $3$ \\
(iii)(b) & $\{0,9,10,12,13,15,16\}\cup[18,\infty)$ & $4$ & $3$ \\
(iii)(c) & $\{0,8,11,13,14\}\cup[16,\infty)$ & $4$ & $3$ \\
(iv) & $\{0,4,8,12\}\cup[14,\infty)$ & $4$ & $4$ \\
\hline
\end{tabular}
\end{center}
\end{ex}

\bigskip

\section{Bounds for the gonality}\label{general}

In this section, we write the semigroup by its connected components,
$$\sss=\{0\}\cup I_1\cup\cdots\cup I_{n-1}\cup[\beta,\infty),\qquad I_i=[\alpha_i,\alpha_i+k_i],$$
where $k_i\ge0$, consecutive components are separated by blocks of gaps, and $\alpha_1=\alpha$
is the multiplicity. Thus the first block of gaps is $[1,\alpha_1-1]$, and $\sss$ has $n$
blocks of gaps. Recall from Lemma~\ref{lem:gonmin} that
$\gon(C)=\min(r+\#D_r)$ with $r>0$, and that $\gon(C)\le\alpha_1$.

We first give a lower bound for $\gon(C)$ depending only on the lengths of the blocks of gaps.
We then establish an upper bound for $\gon(C)$ in terms of $n$, and give necessary and
sufficient conditions for this bound to be attained, which are explicit in terms of the
$\alpha_i$ when every $I_i$ is a single point. Finally, we study curves whose gonality is
smaller than $n+1$.

The lower bound comes from the following observation: every block of gaps is preceded by an
element of $\sss$, and each block of length at least $r$ contains an element of $D_r$. Hence
$\#D_r$ is at least the number of such blocks, which depends only on the lengths of the blocks
of gaps of $\sss$.

\begin{lem}\label{lem:gaps}
Let $C$ be a unicuspidal monomial curve with semigroup $\sss$. For $r>0$, let $g_r$ be the
number of blocks of consecutive gaps of $\sss$ of length at least $r$. Then $\#D_r\ge g_r$.
Consequently,
$$\gon(C)\ge\min\{r+g_r\}.$$
\end{lem}

\begin{proof}
Let $G=[e+1,e+l]$ be a block of gaps with $l\ge r$, where $e\in\sss$ is the element
immediately before it ($e=0$ for the first block). Then $e+r\in\sss+r$ and, since
$e+1\le e+r\le e+l$, also $e+r\in G$, so $e+r\notin\sss$. Hence $e+r\in D_r$, that is, each
block of gaps of length at least $r$ contains an element of $D_r$. Since distinct blocks are
disjoint, they contain distinct such elements, so $\#D_r\ge g_r$. Therefore
$r+\#D_r\ge r+g_r$ for every $r>0$, and the claim follows from \eqref{gonmin}.
\end{proof}

\begin{ex}
Let $\sss=\{0,6,8\}\cup[10,\infty)$. The blocks of gaps are $[1,5]$, $\{7\}$ and $\{9\}$, so
$n=3$, $g_1=3$, $g_r=1$ for $2\le r\le5$ and $g_r=0$ for $r\ge6$. Hence
$\min\{r+g_r\}=2+g_2=3$, and the lemma gives $\gon(C)\ge3$. On the other hand,
$D_2=\{2\}$, so the sheaf $\mathcal O_C\langle1,t^2\rangle$ has degree $3$. Therefore
$\gon(C)=3$, which is smaller than $\min\{\alpha_1,n+1\}=4$.
\end{ex}

The lower bound of Lemma~\ref{lem:gaps} is not always attained. In the next theorem we show
that $\gon(C)\le n+1$ for every curve, and characterize the curves attaining this upper bound.

\begin{thm}\label{thmg}
Let $C$ be a unicuspidal monomial curve with associated semigroup
$\sss=\{0\}\cup[\alpha_1,\alpha_1+k_1]\cup\cdots\cup[\alpha_{n-1},\alpha_{n-1}+k_{n-1}]\cup[\beta,\infty)$,
$n\ge2$, with consecutive components separated by gaps, so that $\sss$ has $n$ blocks of gaps. Then
\begin{itemize}
\item[(i)] $\gon(C)\le n+1$;
\item[(ii)] $\gon(C)=n+1$ if and only if $\alpha_1\ge n+1$ and, for every $r=2,\dots,n$,
$\#D_r\ge n+1-r$;
\item[(iii)] if $k_i=0$ for all $i$, then $\gon(C)=n+1$ if and only if $\alpha_1\ge n+1$ and, for every
$r=2,\dots,n-1$, $\#J_r\le r-1$, where $J_r$$:=\{j\in\{1,\dots,n-1\}:\alpha_j+r\in\sss\}$.
\end{itemize}
\end{thm}

\begin{proof}
\textbf{To prove (i)}, take $r=1$. By \eqref{gonmin}, $\gon(C)\le 1+\#D_1$.
An element $s\in\sss$ satisfies $s+1\notin\sss$ if and only if $s$ is the last element of a
finite component of~$\sss$, so $D_1$ has exactly one element for each of the~$n$ finite
components $\{0\}$, \mbox{$[\alpha_1,\alpha_1+k_1]$}, \dots, \mbox{$[\alpha_{n-1},\alpha_{n-1}+k_{n-1}]$} (the
component $[\beta,\infty)$ contributes nothing). Hence $\#D_1=n$ and $\gon(C)\le n+1$.

\textbf{To prove (ii)}, by (i), $\gon(C)=n+1$ if and only if $\gon(C)\ge n+1$, that is, by
\eqref{gonmin}, if and only if $\alpha_1\ge n+1$ and $r+\#D_r\ge n+1$ for every gap $r$, i.e.\
$\#D_r\ge n+1-r$ for every gap $r$. This is immediate for $r\ge n+1$, and for $r=1$ because
$\#D_1=n$. Since $\alpha_1\ge n+1$, every $2\le r\le n$ is a gap, so the condition reduces to
$\#D_r\ge n+1-r$ for $r=2,\dots,n$.

\textbf{To prove (iii)}, assume $k_i=0$ for all $i$ and $\alpha_1\ge n+1$, and fix $2\le r\le n$. Note that $\#D_r=\#\{s\in\sss: s+r\notin\sss\}$. Since $r\le n<\alpha_1$, we have $r\notin\sss$,
so $s=0$ is counted. If $s\ge\beta$, then $s+r\ge\beta$, hence $s+r\in\sss$ and $s$ is not
counted. Finally, for $1\le j\le n-1$, the element $\alpha_j$ is counted if and only if
$\alpha_j+r\notin\sss$. Therefore
\begin{align*}
\#D_r \;&=\; 1+\#\{j\in\{1,\dots,n-1\}\,|\, \alpha_j+r\notin\sss\} \\
\;&=\; 1+(n-1)-\#J_r \\
\;&=\; n-\#J_r.
\end{align*}
Hence
\[
\#D_r\ge n+1-r
\iff n-\#J_r\ge n+1-r
\iff \#J_r\le r-1 .
\]
For $r=n$ the last inequality always holds, since there are only $n-1$ indices $j$. By (ii),
this proves (iii).
\end{proof}

Combining Theorem~\ref{thmg}(ii) with Lemma~\ref{lem:gaps}, we obtain a simple sufficient
condition for the upper bound to be attained, which depends only on the lengths of the blocks
of gaps.

\begin{cor}\label{cor:biggaps}
Let $C$ be a unicuspidal monomial curve whose semigroup $\sss$ has $n$ blocks of consecutive
gaps. If every block of gaps has length at least $n$, then $\gon(C)=n+1$.
\end{cor}

\begin{proof}
The first block of gaps is $[1,\alpha_1-1]$, so $\alpha_1-1\ge n$, that is, $\alpha_1\ge n+1$.
Moreover, for $r=2,\dots,n$, every block has length at least $r$, so $g_r=n$ and, by
Lemma~\ref{lem:gaps}, $\#D_r\ge n\ge n+1-r$. The result follows from Theorem~\ref{thmg}(ii).
\end{proof}

\begin{ex}
Let $\sss=\{0,4,8\}\cup[12,\infty)$. The blocks of gaps are $[1,3]$, $[5,7]$ and $[9,11]$, so
$n=3$ and every block has length $3$. By Corollary~\ref{cor:biggaps}, $\gon(C)=4$. The
converse does not hold: for $\sss=\{0,4\}\cup[6,\infty)$ we have $n=2$ and the block $\{5\}$ has
length $1$, but $\gon(C)=3=n+1$.
\end{ex}

The upper bound of Theorem~\ref{thmg}(i) is related to a known bound in terms of the genus.

\begin{rem}\label{rem:BN}
By \cite[Thm.~3(ii)]{CFMt}, a rational non-Gorenstein curve of genus $g$ with a unique
non-Gorenstein point, which is unibranch, satisfies $\gon(C)\le\lfloor(g+3)/2\rfloor$. For
unicuspidal monomial curves, this bound also follows from Theorem~\ref{thmg}(i), and holds in
the Gorenstein case as well. Indeed, the first block of gaps has $\alpha_1-1$ elements and each
of the other $n-1$ blocks has at least one, so $g\ge\alpha_1+n-2$. Since $\gon(C)\le\alpha_1$ by
\eqref{gonmin}, we get
$$\gon(C)\le\min\{\alpha_1,n+1\}\le\frac{\alpha_1+n+1}{2}\le\frac{g+3}{2}.$$
The bound is attained, for instance, by $\sss=\{0,4,7,8\}\cup[10,\infty)$, for which $g=6$ and
$\gon(C)=4$.
\end{rem}

Theorem~\ref{thmg} characterizes the curves attaining the upper bound $\gon(C)\le n+1$. We now
turn to curves whose gonality is smaller than $n+1$. Since $\gon(C)\le\alpha_1$ by
\eqref{gonmin}, the gonality drops below $n+1$ whenever $\alpha_1\le n$. A natural question is
then when the gonality equals $\alpha_1$; the next proposition answers it with a criterion of
the same kind as in Theorem~\ref{thmg}(ii).

\begin{prop}\label{prop1}
Let $C$ be a unicuspidal monomial curve with associated semigroup $\sss$ as in
Theorem~\ref{thmg}, and suppose that $2\le\alpha_1\le n+1$. Then $\gon(C)=\alpha_1$ if and only
if, for every $r=2,\dots,\alpha_1-1$, $\#D_r\ge\alpha_1-r$.
\end{prop}

\begin{proof}
By Lemma~\ref{lem:gonmin}, $\gon(C)\le\alpha_1$, so $\gon(C)=\alpha_1$ if and only if
$\gon(C)\ge\alpha_1$, that is, by \eqref{gonmin}, if and only if $r+\#D_r\ge\alpha_1$ for every
gap $r$ of $\sss$, i.e.\ $\#D_r\ge\alpha_1-r$ for every gap $r$. This is immediate for
$r\ge\alpha_1$. For $r=1$, $D_1$ consists of $1$ and of the successor of the last element of
each of the $n-1$ finite components, so $\#D_1=n\ge\alpha_1-1$, since $\alpha_1\le n+1$. Since
every $r$ with $2\le r\le\alpha_1-1$ is a gap, the condition reduces to $\#D_r\ge\alpha_1-r$ for
$r=2,\dots,\alpha_1-1$.
\end{proof}

\begin{rem}
If $\alpha_1>n+1$, then $\gon(C)\le n+1<\alpha_1$ by Theorem~\ref{thmg}(i), so the gonality is
never equal to $\alpha_1$. For $\alpha_1=n+1$, the proposition recovers the case $\alpha_1=n+1$
of Theorem~\ref{thmg}(ii).
\end{rem}

The following family shows that both cases, $\gon(C)=\alpha_1$ and $\gon(C)=n+1$, occur
already among semigroups with equally spaced components.

\begin{cor}\label{cor1}
Let $C$ be the unicuspidal monomial curve with associated semigroup
$\sss=\{0,\alpha,2\alpha,\dots,(n-1)\alpha\}\cup[n\alpha,\infty)$, where $n\ge2$ and $\alpha\ge2$.
Then
$$\gon(C)=\min\{\alpha,\,n+1\}.$$
\end{cor}

\begin{proof}
Here $k_i=0$ and $\alpha_j=j\alpha$ for all $j$. Let $r$ be such that $2\le r<\alpha$. Then
$j\alpha+r$ is not a multiple of $\alpha$ and is smaller than $n\alpha$ for $0\le j\le n-1$, so
$j\alpha+r\notin\sss$.

If $\alpha\ge n+1$, then $\alpha_1$$=\alpha\ge n+1$ and, for $r=2,\dots,n-1$, no $\alpha_j+r$ lies in
$\sss$. By Theorem~\ref{thmg}(iii), $\gon(C)=n+1$.

If $\alpha\le n$, then for $r=2,\dots,\alpha-1$ we have
$D_r$$=\{r,\alpha+r,\dots,(n-1)\alpha+r\}$, so $\#D_r$$=n\ge\alpha-r$. By Proposition~\ref{prop1}, $\gon(C)=\alpha$.
\end{proof}

In the results above, the gonality is either the multiplicity $\alpha_1$ or the maximum $n+1$.
In fact, much smaller values also occur. In the next result we exhibit a family of semigroups,
built from blocks translated by a fixed step $r$, whose gonality $r+1$ is strictly smaller
than both $\alpha_1$ and $n+1$.

\begin{prop}\label{prop2}
Let $r\ge2$, $\alpha\ge r+2$, $k,k_1\ge0$ and $2\le\varepsilon\le r$. Set $\eta=\alpha+kr+\varepsilon$,
$\beta=\eta+(k_1+1)r$, and suppose that
$$\sss=\{0\}\cup\{\alpha,\alpha+r,\dots,\alpha+kr\}\cup\bigcup_{j=0}^{k_1}[\,\eta+jr,\ \eta+jr+r-2\,]\cup[\beta,\infty)$$
is a semigroup. Let $n=k+k_1+3$ be its number of blocks of gaps and assume $r<n$. Then
$D_r=\{r\}$ and
$$\gon(C)=r+1<\min\{\alpha,\,n+1\},$$
which is computed by the sheaf $\mathcal O_C\langle1,t^r\rangle$.
\end{prop}

\begin{proof}
For $s>0$, recall that $\deg\mathcal O_C\langle1,t^s\rangle=s+\#D_s$. We first show that
$s=r$ gives degree $r+1$, and then that the degree is greater than $r+1$ for every $s\ne r$.

Let $s=r$. Since $r<\alpha$, $r\in D_r$. For $i<k$, $(\alpha+ir)+r=\alpha+(i+1)r\in\sss$, and
$(\alpha+kr)+r=\eta+(r-\varepsilon)$ lies in $[\eta,\eta+r-2]$ because $2\le\varepsilon\le r$.
Each block $[\eta+jr,\eta+jr+r-2]$ is translated onto the next one for $j<k_1$, and onto
$[\beta,\beta+r-2]$ for $j=k_1$. Since also $[\beta,\infty)+r\subset\sss$, we get $D_r=\{r\}$,
so $\mathcal O_C\langle1,t^r\rangle$ has degree $r+1$ and $\gon(C)\le r+1$.

Now let $s\ne r$. If $s\ge r+2$, then $s+\#D_s\ge s>r+1$. If $s=r+1$, then $s<\alpha$, so $s\in D_s$ and $s+\#D_s\ge r+2$. If $s=1$, then $D_1$ consists of $1$ and
of the successor of the last element of each of the $n-1$ finite components, so
$1+\#D_1=n+1>r+1$. Finally, let $2\le s\le r-1$. Since $s<\alpha$, $s\in D_s$; moreover,
$\alpha+ir+s\in D_s$ for $0\le i<k$, and $\eta+jr+r-1\in D_s$ for $0\le j\le k_1$, since
$(\eta+jr+r-1)-s$ lies in the $j$-th block. Hence $\#D_s\ge k+k_1+2=n-1$ and
$s+\#D_s\ge s+n-1\ge n+1>r+1$. By \eqref{gonmin}, $\gon(C)=r+1$.
\end{proof}

We close this section with some examples showing that each of the situations described above
actually occurs: the gonality may attain the upper bound $n+1$, it may equal the multiplicity
$\alpha_1$, and it may be strictly smaller than both of them.
 
\begin{ex}\label{ex:table}
Consider the semigroups in the table below. In~(a), \mbox{$\gon(C)=n+1$} by Theorem~\ref{thmg}(ii).
Examples (b) and (c) illustrate Corollary~\ref{cor1}: in~(b), we have $\gon(C)=\alpha_1<n+1$ by
Proposition~\ref{prop1}, and in (c), $\gon(C)=n+1$ by Theorem~\ref{thmg}(iii). In (d),
$\alpha_1=4$ but the criterion of Proposition~\ref{prop1} fails for $r=2$, since $\#D_2=1$, so
$\gon(C)=3<\alpha_1$. Examples (e) and (f) belong to the family of Proposition~\ref{prop2}, with
$r=4$ and $r=3$ respectively, so $\gon(C)=r+1$, which is smaller than both $\alpha_1$ and $n+1$.
\medskip
\begin{center}
\renewcommand{\arraystretch}{1.1}
\begin{tabular}{llcc}
\hline
 & $\sss$ & $n$ & $\gon(C)$ \\
\hline
(a) & $\{0\}\cup[5,6]\cup[10,\infty)$ & $2$ & $3$ \\
(b) & $\{0,3,6,9\}\cup[12,\infty)$ & $4$ & $3$ \\
(c) & $\{0,6,12\}\cup[18,\infty)$ & $3$ & $4$ \\
(d) & $\{0,4,6\}\cup[8,\infty)$ & $3$ & $3$ \\
(e) & $\{0,12\}\cup[14,16]\cup[18,20]\cup[22,24]\cup[26,\infty)$ & $5$ & $5$ \\
(f) & $\langle 6,9,20,23\rangle$ & $12$ & $4$ \\
\hline
\end{tabular}
\end{center}
\end{ex}

\subsection*{Acknowledgments:} During the preparation of this work, the authors used the AI assistant Claude to help develop and verify proofs of the results, derive consequences of the main theorem, check the examples computationally, and draft and revise the manuscript. All suggestions, including every proof, were independently checked by the authors, who take full responsibility for the content and accuracy of this article.

\end{document}